\documentclass[11pt,a4paper]{article}
\usepackage[margin=28mm]{geometry}
\usepackage{amsmath,amssymb,amsthm,mathtools}
\usepackage{tikz-cd}
\usepackage[T1]{fontenc}
\usepackage{lmodern,dsfont}
\usepackage{microtype}
\allowdisplaybreaks
\newtheorem{theorem}{Theorem}[section]
\newtheorem{proposition}[theorem]{Proposition}
\newtheorem{lemma}[theorem]{Lemma}
\newtheorem{corollary}[theorem]{Corollary}
\theoremstyle{definition}
\newtheorem{definition}[theorem]{Definition}
\newtheorem{remark}[theorem]{Remark}
\newcommand{\C}{\mathcal C}
\newcommand{\Sbase}{\mathcal S}
\newcommand{\Pclass}{\mathcal P}
\newcommand{\J}{\mathcal J}
\newcommand{\A}{\mathbb A}
\newcommand{\PP}{\mathbb P}
\newcommand{\Z}{\mathbb Z}
\newcommand{\one}{\mathds{1}}
\newcommand{\Nis}{\mathrm{Nis}}
\DeclareMathOperator{\cofib}{cofib}
\DeclareMathOperator{\Bl}{Bl}
\DeclareMathOperator{\Loc}{Loc}
\DeclareMathOperator{\Spec}{Spec}
\DeclareMathOperator{\Sm}{Sm}
\DeclareMathOperator{\Cat}{Cat}
\DeclareMathOperator{\CAlg}{CAlg}
\DeclareMathOperator{\Sp}{Sp}
\DeclareMathOperator{\Sh}{Sh}
\DeclareMathOperator{\End}{End}
\DeclareMathOperator{\Map}{Map}

\newcommand{\sq}{\square}
\newcommand{\ps}{\mathrm{ps}}
\title{Low-Rank Geometric Criteria for the Six Operations in\\Motivic Homotopy Theory}
\author{Chenqingshui Huang}
\date{}
\newcommand{\R}{\mathcal R}
\newcommand{\E}{\mathcal E}
\newcommand{\D}{\mathcal D}
\newcommand{\id}{\mathrm{id}}
\newcommand{\tr}{\mathrm{tr}}
\newcommand{\Th}{\mathrm{Th}}
\newcommand{\gys}{\mathrm{gys}}
\newcommand{\iso}{\xrightarrow{\sim}}
\newcommand{\defm}{\mathrm{def}}
\newtheorem{construction}[theorem]{Construction}
\newtheorem{conjecture}[theorem]{Conjecture}
\makeatletter
\renewcommand{\@seccntformat}[1]{\csname the#1\endcsname\quad}
\makeatother
\begin{document}
\maketitle

\begin{abstract}
We give a rank-two presentation $\mathcal R_2$
of non-$\mathbb A^1$-invariant motivic homotopy theory with
Nisnevich descent by reducing elementary blow-up excision to
the rank-two case.
This identifies $\mathbb A^1$-localization with $T$-stabilization
in $\mathcal R_2$ and thus recovers Morel--Voevodsky's stable
motivic homotopy theory.
Pursuing an analogous low-rank principle for the six operations,
we prove that Gysin compatibility in codimensions one and two
determines compatibility with all smooth projective traces,
thereby obtaining a geometric criterion for lifting the initiality
of $\mathcal R_2$ to pullback formalisms with trace-preserving
morphisms.
\end{abstract}

\section{Introduction}
The construction of motivic homotopy theory and its six-functor structure usually involves geometric objects of arbitrary dimension. A natural question is to what extent the geometric relations and the compatibility of the operations involved can be determined by low-rank geometry.

We study this question within the  pullback formalisms \cite{DG22}. Taking the non-$\mathbb A^1$-invariant motivic homotopy theory developed by Annala, Hoyois and Iwasa \cite{AHI24a} as our starting point, we investigate the relations between blow-up excision, stabilization and the six operations.

\paragraph{Rank-two presentation.}
Let
\(
\mathcal C_0(S)
=\operatorname{Sh}_{\mathrm{Nis}}(\operatorname{Sm}_S,\operatorname{Sp}),
\)
and denote by $D_n(S)$ the blow-up defect along the zero section
$S\rightarrow\mathbb A_S^n$.
By comparing two iterated blow-ups induced by nested closed immersions, we prove that elementary blow-up excision of arbitrary rank is generated by the rank-two case (Theorem~3.11), i.e.,
\[
\operatorname{Loc}^{\otimes}\{D_2(S)\}
=
\operatorname{Loc}^{\otimes}\{D_n(S)\mid n\geq1\}.
\]
This relation can also be characterized by a boundary comparison between two projective compactifications of $\mathbb A^2$.
Setting $P=\mathbb P^1/\infty$, we thus obtain a rank-two presentation of the above theory with Nisnevich descent (Proposition~3.21)
\[
\mathcal R_2
:=
\bigl(\mathcal C_0/\langle D_2\rangle\bigr)[P^{-1}]
\cong\mathrm{MS}^{\mathrm{Nis}}.
\]

\paragraph{$\mathbb A^1$-localization as stabilization.}
In $\mathcal R_2$, there is a canonical comparison between two quotients of the projective line
\[
c:P\longrightarrow T:=\mathbb A^1/\mathbb G_m.
\]
Using the splitting of the corresponding cofiber triangle, we prove that imposing $\mathbb A^1$-invariance, inverting $c$ and making $T$ tensor-invertible have the same universal property (Theorems~4.5 and~4.6).
In particular, there are canonical equivalences of pullback formalisms
\[
\mathcal L_{\mathbb A^1}\mathcal R_2
\cong\mathcal R_2[c^{-1}]
\cong\mathcal R_2[T^{-1}]
\cong\mathcal{SH},
\]
thereby recovering Morel--Voevodsky's stable motivic homotopy theory by $T$-stabilization alone.

\paragraph{Low-codimension criterion and initiality.}
Motivated by the above rank-two presentation, we further investigate whether the six operations admit an analogous low-rank criterion.
Under the assumptions of Section~5, we prove that a morphism of pullback formalisms preserves all smooth projective traces if and only if it preserves the Gysin maps associated with regular closed immersions of codimensions one and two (Theorem~5.8).

For $F:\mathcal R_2\to\mathcal E$, the deformation construction relates this criterion to the geometric rank-two presentation.
$F$ automatically preserves two families of low-codimensional Gysin maps and hence smooth projective traces with arbitrary coefficients under a normalization condition~(N), and
\[
F_Bp_*^{\mathcal R_2}
\xrightarrow{\sim}
p_*^{\mathcal E}F_Y
\]
is an equivalence (Theorem~5.18).
Consequently, the initiality of $\mathcal R_2$ among the underlying pullback formalisms lifts to the category in which morphisms are required to preserve smooth projective traces (Corollary~5.19).

Finally, the common blow-up of Section~3 and the deformation Gysin construction of Section~5 suggest a more general principle of low-rank generation.
We conjecture that there exists a uniform finite rank bound $r\geq2$ such that the relevant geometric comparisons, Gysin maps and their compatibility diagrams can all be generated by basic comparisons of rank at most $r$ (Conjecture~6.2).

\section{Pullback formalisms}
We assume that $\Sbase$ is a small arbitrary category which is finitely complete with a final object denoted $\one_{\Sbase}$. The class $\Pclass\subseteq\Sbase$ is a subcategory satisfying the following conditions: 

(1) Any isomorphism is in $\Pclass$. 

(2) It is stable under pullbacks along all morphisms of $\Sbase$, that is, for any morphism $f:X\to Y$ in $\Pclass$ and any morphism $Y'\to Y$, the pullback $X'=Y'\times_Y X$ is representable in $\Sbase$ and the projection $f':X'\to Y'$ is in $\Pclass$.

Let the functor $\C$ be a fibered category over $\Sbase$, $\C:\Sbase^{\mathrm{op}}\to\CAlg(\Cat_\infty)$. $\Cat_\infty$ is a symmetric monoidal $\infty$-category.

Given a morphism $f:S'\to S$ of $\Sbase$, we denote the corresponding pullback symmetric monoidal functor $f^*$ by $f^*:\C(S)\to\C(S')$ which preserves the tensor product $f^*M\otimes_{S'}f^*N\xrightarrow{\sim}f^*(M\otimes_S N)$ and the unit of $\C(S)$, $f^*(\one_S)\xrightarrow{\sim}\one_{S'}$. $\one_S$ (resp $\otimes_S$) is the tensor unit (resp. product) of $\C(S)$.

\begin{definition}[$\Pclass$-adjointable]
If for each morphism $p:S'\to S\in\Pclass$ the corresponding inverse image functor $p^*:\C(S)\to\C(S')$ admits a left adjoint $p_\#:\C(S')\to\C(S)$, the fibred category $\C$ over $\Sbase$ becomes a pre-$\Pclass$-fibred category $\C$ over $\Sbase$.
\end{definition}
\begin{definition}[Pullback formalism]
A pullback formalism over $\Sbase$ is a functor
\[\C:\Sbase^{\mathrm{op}}\to\CAlg(\Cat_\infty)\]
that is $\Pclass$-adjointable and satisfies:

(1) ($\Pclass$-bc) for each cartesian square
\[\begin{tikzcd}S & S'\arrow[l,"p"']\\t\arrow[u,"f"] & t'\arrow[l,"p'"]\arrow[u,"f'"']\end{tikzcd}\]
in $\Sbase$ with $p$ (and hence $p'$) in $\Pclass$, the Beck-Chevalley exchange transformation
\[p'_\#(f')^*\longrightarrow f^*p_\#\]
is an equivalence;

(2) ($\Pclass$-pf) the Beck-Chevalley exchange transformation
\[p_\#(p^*(\cdot)\otimes\cdot)\longrightarrow\cdot\otimes p_\#(\cdot)\]
is an equivalence.
\end{definition}
A morphism between pullback formalisms (over $\Sbase$) is a natural transformation $\phi:\C\to\C'$ such that for each $p:S'\to S$ in $\Pclass$, the exchange transformation $p_\#\phi\to\phi p_\#$ is an equivalence and preserves colimits.

For $p:X\to S$, we write $M_S(X):=p_\#\one_X$. Then $M_S(X\times_S Y)\cong M_S(X)\otimes M_S(Y)$ follows from $\Pclass$-bc and $\Pclass$-pf.

Now assume that $\Cat_\infty$ is presentable in the following part.
\begin{proposition}
Let $\C_0(S)=\Sh_\Nis(\Sm_S,\Sp)$ and $M_S(X)=\mathcal L_\Nis\Sigma_+^\infty h_X\in\C_0$. $S$ is a separated finite-type $\Spec\Z$-scheme. $\Sm_S$ is the category of smooth separated finite type $S$-schemes, and $p$ is a smooth morphism. $\C_0(S)$ constitutes the fiber of the pullback formalism in definition 2.2, and $\C_0$ constitutes the pullback formalism of definition 2.2.
\end{proposition}
\noindent\textit{Proof.} Left to the reader.
\begin{remark}
To simplify the subsequent proof, we work with $\Spec\Z$. The same arguments apply equally to $\mathbb C$.
\end{remark}
The universal properties in this article are all stated in $\C_0$ pullback formalisms. The following constructions are carried out fiberwise. We will show that they define pullback formalisms at the end of Section 3.

For arbitrary morphisms between smooth schemes $A\to X$, we write $X/A$ for
\[\cofib(M_S(A)\to M_S(X))\]
in $\C_0$, which does not indicate a scheme quotient.
\section{Geometric rank-two presentation}
We denote the blow-up square
\[\begin{tikzcd}E=\widetilde X\times_X Z\arrow[r]\arrow[d]&\widetilde X=\Bl_Z X\arrow[d]\\ Z\arrow[r]&X\end{tikzcd}\]
by $\sq$ and $M_S(\sq)$ becomes the homotopy pushout blow-up square
\[M_S(\sq):\quad\begin{tikzcd}M_S(E)\arrow[r]\arrow[d]&M_S(\widetilde X)\arrow[d]\\M_S(Z)\arrow[r]&M_S(X)\end{tikzcd}\]
in $\C$. When $M_S(\Bl_Z X)\amalg_{M_S(E)}M_S(Z)\to M_S(X)$ is an equivalence, we denote the blow-up square by $M_S(\sq)_\ps$.
\begin{definition}
A closed immersion $Z\hookrightarrow X$ is called an elementary center of codimension $n$ if, Zariski-locally, $Z\cap U_i\hookrightarrow U_i$ on $X=\bigcup_i U_i$ is isomorphic to a zero section $0:Y\to\A_Y^n$.
\end{definition}
\begin{definition}
A pullback formalism $\C$ satisfies elementary blow-up excision
if, for every $S$ and every elementary center $Z\hookrightarrow X$
in $\Sm_S$, the associated blow-up square is sent by $M_S$ to
a pushout square in $\C(S)$, i.e., the canonical morphism
\[
M_S(\Bl_Z X)\amalg_{M_S(E)}M_S(Z)
\longrightarrow M_S(X)
\]
is an equivalence.

We say that $\C$ satisfies smooth blow-up excision if the same
condition holds for every closed immersion $Z\hookrightarrow X$
in $\Sm_S$.
\end{definition}
\begin{definition}
Let $Z\hookrightarrow X$ be a closed immersion in $\Sm_S$. We define
\[\Delta_S(X,Z)=\cofib(M_S(\Bl_Z X)\amalg_{M_S(E)}M_S(Z)\to M_S(X)).\]
The rank $n$ elementary blow-up defect is denoted by $D_n(S)=\Delta_S(\A_S^n,0_S)$, $n\geq 1$.
\end{definition}
We only consider the case of $n\geq2$ in what follows, since the blow-up of an effective Cartier divisor is the identity, $D_1(S)\cong0$, given by $\Bl_{0_S}\A_S^1\cong\A_S^1$.
\begin{definition}
Let $\C$ be a stable symmetric monoidal $\infty$-category. For a set of
objects $\mathcal G\subseteq\C$, the localizing tensor ideal generated by $\mathcal G$ is the smallest full stable subcategory $\J$ that contains $\mathcal G$, satisfying the following conditions:

(1) $\J$ is closed under all colimits.

(2) $\J$ is closed under all shifts and cofibers. 

(3) $\J\otimes\C\subseteq\J$.

We define the localizing tensor ideal
\[\J_{eb}(S)=\Loc^\otimes\{D_n(S)\mid n\geq1\}\]
and $\J_2(S)=\Loc^\otimes\{D_2(S)\}$.
\end{definition}
\begin{lemma}
In a stable $\infty$-category, we have
\[\Delta_S(X,Z)\cong\cofib(\Bl_Z X/E\to X/Z).\]
$M_S(\sq)$ is a pushout if and only if the map $\Bl_Z X/E\xrightarrow{\sim}X/Z$ is an equivalence, or equivalently, $\Delta_S(X,Z)\cong0$.
\end{lemma}
\begin{proof}
By the Fubini theorem for finite colimits in a stable category:
\[\cofib(B\amalg_A C\to D)\cong\cofib(\cofib(A\to B)\to\cofib(C\to D)).\]
where
\[\begin{tikzcd}M_S(E)\arrow[r]\arrow[d]&M_S(\widetilde X)\arrow[d]\\M_S(Z)\arrow[r]&M_S(X)\end{tikzcd}\qquad\text{as}\qquad\begin{tikzcd}A\arrow[r]\arrow[d]&B\arrow[d]\\C\arrow[r]&D\end{tikzcd}\]
follows immediately.
\end{proof}
\begin{lemma}
For $Y\in\Sm_S$, the elementary blow-up defect of the smooth $S$-scheme $Y$ satisfies $\Delta_S(\A_Y^n,Y)\cong M_S(Y)\otimes D_n(S)$.
\end{lemma}
\begin{proof}
The base change of an elementary blow-up square is
\[\begin{tikzcd}E_0=\PP_S^{n-1}\arrow[r]\arrow[d]&\widetilde X_0=\Bl_{0_S}\A_S^n\arrow[d]\\S\arrow[r]&Y_0=\A_S^n\end{tikzcd}\quad\longrightarrow\quad\begin{tikzcd}E_0\times_S Y\arrow[r]\arrow[d]&\widetilde X_0\times_S Y\arrow[d]\\Y\arrow[r]&\A_S^n\times_S Y\end{tikzcd}\]
and by $M_S(X\times_S Y)\cong M_S(X)\otimes M_S(Y)$, we obtain
\[\begin{tikzcd}M_S(E_0)\otimes M_S(Y)\arrow[r]\arrow[d]&M_S(\widetilde X_0)\otimes M_S(Y)\arrow[d]\\M_S(S)\otimes M_S(Y)\arrow[r]&M_S(\A_S^n)\otimes M_S(Y)\end{tikzcd}\]
in $\C_0$. Substituting this into Definition 3.3, yields
\begin{align*}
\Delta_S(\A_Y^n,Y)&=\cofib((M_S(\widetilde X_0)\otimes M_S(Y))\amalg_{M_S(E_0)\otimes M_S(Y)}(M_S(S)\otimes M_S(Y))\\
&\qquad\to M_S(\A_S^n)\otimes M_S(Y))\\
&\cong\cofib(M_S(\widetilde X_0)\amalg_{M_S(E_0)}M_S(S)\to M_S(\A_S^n))\otimes M_S(Y)\\
&\cong D_n(S)\otimes M_S(Y).
\end{align*}
\end{proof}
\begin{lemma}
Let $\Phi:\C_0(S)\to\mathcal E$ be a colimit-preserving
functor between stable $\infty$-categories whose kernel
is a tensor ideal. Let $\{U_\alpha\to X\}_{\alpha\in A}$
be a Zariski open cover on which the elementary center
$Z\hookrightarrow X$ is identified with standard zero
sections, and denote the restriction of the blow-up
square in $\C_0(S)$ to $U_\alpha$ by $\sq_\alpha$.
Assume that $\Phi(\sq_\alpha)$ is a pushout square
for every $\alpha\in A$. Then $\Phi(\sq)$ is a
pushout square. Excision also holds for Nisnevich
neighbourhoods of the center.
\end{lemma}
\begin{proof}
Since $\Phi$ preserves colimits,
\(
\Phi(\operatorname{totCofib}(\sq))
\cong\operatorname{totCofib}(\Phi(\sq)),
\)
hence $\operatorname{totCofib}(\Phi(\sq_\alpha))
\cong0$ for each $\alpha\in A$.

The blow-ups commute with restriction to open
subschemes. For an open immersion
$U_\alpha\hookrightarrow X$, we have
$\Bl_Z X|_{U_\alpha}\cong
\Bl_{Z\cap U_\alpha}U_\alpha$.

Write $(U_\alpha,Z\cap U_\alpha)
\cong(\A^n_{Y_\alpha},Y_\alpha)$.
For any open subscheme $V\subseteq U_\alpha$,
put $Y_V=Z\cap V$. By excision around the center
and Lemma 3.6,
\[
\Delta_S(V,Y_V)\cong M_S(Y_V)\otimes D_n(S).
\]
Since $Y_V$ is a retract of $Y_\alpha\times_S Y_V$
via the graph of $Y_V\hookrightarrow Y_\alpha$
and the second projection, $\Delta_S(V,Y_V)$
is a retract of
$\Delta_S(U_\alpha,Y_\alpha)\otimes M_S(Y_V)$,
and hence belongs to $\ker\Phi$.

The \v{C}ech cover of $X=\bigcup_\alpha U_\alpha$
thus gives
\[
\operatorname{totCofib}(\Phi(\sq))
\cong
\operatorname*{colim}_{[k]\in\Delta^{\mathrm{op}}}
\coprod_{\alpha_0,\ldots,\alpha_k}
\operatorname{totCofib}
(\Phi(\sq_{\alpha_0\cdots\alpha_k}))
\cong0,
\]
where $\sq_{\alpha_0\cdots\alpha_k}$ denotes the
restriction to $U_{\alpha_0}\cap\cdots\cap
U_{\alpha_k}$, since colimits commute.
Therefore $\Phi(\sq)$ is a pushout.

For the excision assertion, let $U\to X$ be an
\'etale neighbourhood of the center $Z\subseteq X$
with $U\times_X Z\xrightarrow{\sim}Z$.
Since the total cofiber vanishes on the complement
of $Z$, the Nisnevich distinguished square gives
\(
\operatorname{totCofib}(\sq)
\cong\operatorname{totCofib}(\sq|_U)
\)
after applying the Nisnevich sheaf relation.
\end{proof}
\begin{proposition}
$\C_0(S)/\J_{eb}(S)$ is a universal stable symmetric monoidal Nisnevich quotient
\[\begin{tikzcd}\C_0(S)\arrow[r,"F"]\arrow[d]&\mathcal E\\\C_0(S)/\J_{eb}\arrow[ur]&\end{tikzcd}\]
$F$ is an arbitrary colimit-preserving symmetric monoidal functor such that $D_n=0$. The decomposition is unique.

It satisfies elementary blow-up excision and moreover the smooth blow-up excision.
\end{proposition}
\begin{proof}
By lemma 3.6 for every elementary center $Z\hookrightarrow X$, $(Z\cap U_i\hookrightarrow U_i)\cong$
$(Y_i\to\A_{Y_i}^{n_i})$, $\{U_i\}$ is a Zariski cover of $X$. Therefore $\Delta_S(U_i,Z\cap U_i)\cong M_S(Y_i)\otimes D_{n_i}(S)\in\J_{eb}(S)$ gives $\Delta_S(U_i,Z\cap U_i)\cong0$ in $\C_0(S)/\J_{eb}(S)$. By lemma 3.7, $\Delta_S(X,Z)\cong0$ for every $Z\hookrightarrow X$, thus every blow-up square becomes a pushout.

By $F(D_n(S))\cong0$ $\forall n\geq1$, we get $F(\J_{eb}(S))=0$, which establishes the universal property. Finally, elementary blow-up excision implies smooth blow-up excision by [AHI24a, Proposition 2.2].
\end{proof}
We now choose a coordinate $x_1,\ldots,x_n$ on $X=\A_S^n$, $n\geq3$.

In codimension $n$, let $Z=V(x_1,\ldots,x_n)$, and in codimension $2$, let $W=V(x_1,\ldots,x_2)\cong\A_S^{n-2}$.

In order to prove theorem 3.11, using the induction hypothesis $D_2=0$, we want to prove that the codimension $n$ blow-up
\[\begin{tikzcd}E=\PP_S^{n-1}\arrow[r]\arrow[d]&U=\Bl_Z X\arrow[d]\\Z\arrow[r]&X\end{tikzcd}\]
satisfies $U/E\cong X/Z$. Our goal is to construct two quotient squares
\[\begin{tikzcd}\bullet\arrow[r]\arrow[d]&\bullet\arrow[d]\\\bullet\arrow[r]&X/Z\end{tikzcd}\qquad\text{and}\qquad\begin{tikzcd}\bullet\arrow[r]\arrow[d]&\bullet\arrow[d]\\\bullet\arrow[r]&U/E\end{tikzcd}\]
such that the remaining three vertices of each square are equivalent to each other, which gives $U/E\cong X/Z$.

The key idea is to compare the diagrams induced by two different factorizations of a common blow-up. This suggests a more general principle of low-rank generation for motivic diagrams, formulated as a conjecture in Section 6.

\begin{lemma}
The following blow-ups commute:

(a) First blow up codimension $n$ $U:=\Bl_Z X$, then blow up codimension $2$ $Y_A:=\Bl_{\widetilde W}U$, where $\widetilde W\subset U$ is a strict transform.

(b) First blow up codimension $2$ $V:=\Bl_W X$
\[\begin{tikzcd}E_W\cong\PP_S^1\times_S\A_S^{n-2}\arrow[r]\arrow[d]&V\arrow[d]\\W\arrow[r]&X\end{tikzcd}\]
then blow up codimension $n-1$ $Y_B:=\Bl_{Z'}V$, $Z':=V\times_X Z$.

In other words, $Y_A\cong Y_B$. Denote $Y:=\Bl_{\widetilde W}U\cong\Bl_{Z'}V$.
\end{lemma}
\begin{proof}
$x_1$-chart of $V$: $x_1=t$ $x_2=tb$. $Z'=V(t,x_3,\ldots,x_n)$. $Z'=V\times_X Z\cong\PP_S^1$

$\operatorname{codim}_V(Z')=n-1$.

(i) $t$-chart: $x_j=tu_j$ ($j\geq3$) $x_3=tu_3,\ldots,x_n=tu_n$. It is the same as the $x_1$-chart of $U$: $x_1=t$ $x_2=tv_2$ $x_j=tu_j$ $j\geq3$, when $v_2=b$ and $\widetilde W\cap U_{x_1}=\varnothing$;

(ii) $x_j$-chart ($j\geq3$): $t=x_j a$ $x_k=x_j u_k$ ($k\geq3$ $k\neq j$). Substituting the first blow-up $x_1=t$ $x_2=tb$ into it, we get $x_1=x_j a$ $x_2=x_j ab$. It is the same as the $x_j$-chart of $U$: $x_1=x_j v_1$ $x_2=x_j v_2$ $x_k=x_j u_k$ when $v_1=a$ $v_2=ab$ ($v_2=v_1 b$).

We obtain the result for the $x_2$-chart of $x_2=t'$ $x_1=t'b'$ using the same method. We quickly check that the local coordinate transitions of (a) and (b) are the same.

The transition functions yield a global $\Bl_{\widetilde W}U\cong\Bl_{Z'}V$, that is, $Y_A\cong Y_B$.
\end{proof}
\begin{lemma}
Let $G$ and $F$ be the exceptional divisors of the second blow-ups in 3.9.a and 3.9.b, therefore $F\cong\Bl_L E$, $L:=\widetilde W\cap E\cong\PP_S^{n-3}$, $K=F\cap G\cong\PP_S^1\times_S L$ satisfy $G\to E_W=\mathrm{id}_{\PP_S^1}\times(\widetilde W\to W)$ and the morphism $K\to Z'$ is the first projection.
\end{lemma}
\begin{proof}
(1) $L$: Since $Z\subset W\subset X$ $\widetilde W\cong\Bl_Z W$ $W\cong\A_S^{n-2}$, the exceptional divisor $L=\widetilde W\cap E\cong\PP_S^{n-3}$.

(2) $G$: $\operatorname{codim}_U(\widetilde W)=2$, $G=\PP(N_{\widetilde W/U})\cong\PP(\mathcal O_{\widetilde W}^{\oplus2})$, by the transition functions, we get $G\cong\PP^1\times\widetilde W$.

(3) $F$ is the inverse image of $E\subset U$ in $Y=\Bl_{\widetilde W}U$, thus $F\cong\Bl_{\widetilde W\cap E}E$, by $L\cong\PP_S^{n-3}$, we obtain $F\cong\Bl_L E$.

(4) $K$: restricting $G=\PP^1\times\widetilde W$ to $L\subset\widetilde W$ yields $K\cong\PP_S^1\times_S L$.

(5) By lemma 3.9, $G\to E_W\cong\PP_S^1\times_S W$ preserves the projective normal direction and the strict transform morphism on the base. Thus it identifies with $\mathrm{id}_{\PP_S^1}\times(\widetilde W\to W)$. Since $K\cong\PP_S^1\times_S L$ and $Z'\cong\PP_S^1$, the morphism $K\to Z'$ is the first projection: $K=\PP_S^1\times_S L\to Z'=\PP_S^1$.
\end{proof}
So far we obtain the target quotient square
\[\begin{tikzcd}G/K\arrow[r]\arrow[d]&Y/F\arrow[d]\\\widetilde W/L\arrow[r]&U/E\end{tikzcd}\]
by $G$ and $F$. We also can construct
\[\begin{tikzcd}E_W/Z'\arrow[r]\arrow[d]&V/Z'\arrow[d]\\W/Z\arrow[r]&X/Z\end{tikzcd}\]
for the targeted $X/Z$ by $E_W$ and
\[\begin{tikzcd}Z'\arrow[r]\arrow[d]&Z'\arrow[d]\\Z\arrow[r]&Z\end{tikzcd}\]
thus it is able to prove theorem 3.11 via induction.
\begin{theorem}
In $\C_0(S)$, $\J_2(S)=\J_{eb}(S)$ for every $S$, that is, if the colimit-preserving symmetric monoidal functor $\Phi:\C_0(S)\to\mathcal E$ kills $D_2(S)$, it equally kills every $D_n(S)$.
\end{theorem}
\begin{proof}
The cases $n=1,2$ are immediate. Assume that $D_j=0$ ($1\leq j<n$). By lemma 3.7, the squares
\[\begin{tikzcd}K\arrow[r]\arrow[d]&F\arrow[d]\\L\arrow[r]&E\end{tikzcd}\qquad\begin{tikzcd}G\arrow[r]\arrow[d]&Y\arrow[d]\\\widetilde W\arrow[r]&U\end{tikzcd}\]
are pushouts. The inclusion of exceptional divisors and their intersections induces a natural transformation from the first square to the second. Taking the cofiber of each vertex yields the pushout quotient square
\[\begin{tikzcd}G/K\arrow[r]\arrow[d]&Y/F\arrow[d]\\\widetilde W/L\arrow[r]&U/E\end{tikzcd}\]
since finite colimits commute in a stable $\infty$-category.

By lemma 3.9, $Z'\subset V$ is locally like a standard zero section of codimension $n-1$. The induction hypothesis $D_{n-1}(S)=0$ and lemma 3.7 give a blowdown quotient equivalence
\[Y/F\xrightarrow{\sim}V/Z'\]
Similarly, $Z\subset W\cong\A^{n-2}$ is locally like a standard zero section of codimension $n-2$. The induction hypothesis $D_{n-2}(S)=0$ yields the equivalence
\[\widetilde W/L\xrightarrow{\sim}W/Z.\]
The codimension 1 case follows immediately from the fact that the blow-up along an effective Cartier divisor $Z\subset W$ is the identity. By lemma 3.10,
\begin{align*}
G/K&\cong(\PP_S^1\times_S\widetilde W)/(\PP_S^1\times_S L)\cong M_S(\PP_S^1)\otimes(\widetilde W/L)\xrightarrow{\sim}M_S(\PP_S^1)\otimes(W/Z)\cong E_W/Z'.
\end{align*}
Since $W\subset X$ is a codimension 2 center and $D_2(S)=0$
\[\begin{tikzcd}E_W\arrow[r]\arrow[d]&V\arrow[d]\\W\arrow[r]&X\end{tikzcd}\]
is a pushout, taking the cofiber of each vertex along the natural transformation gives the pushout quotient square
\[\begin{tikzcd}E_W/Z'\arrow[r]\arrow[d]&V/Z'\arrow[d]\\W/Z\arrow[r]&X/Z\end{tikzcd}\]
So far we obtained the equivalences of three pairs of vertices of two quotient squares. Since both squares are pushouts, the induced map on the fourth pair of vertices is also an equivalence. Hence
\[U/E\cong X/Z,\]
by lemma 3.5, $D_n=0$ the inclusion is completed.

Consequently, $\J_{eb}(S)\subseteq\J_2(S)$. The reverse inclusion is completed by $D_2(S)\in\J_{eb}(S)$. Thus $\J_2(S)=\J_{eb}(S)$.
\end{proof}
\begin{corollary}
Let $\J_{\leq r}(S)=\Loc^\otimes\{D_j(S)\mid1\leq j\leq r\}$. Then $\J_{\leq r}(S)=\J_{eb}(S)$ for all $r\geq2$.
\end{corollary}
\begin{proof}
$\J_2\subseteq\J_{\leq r}\subseteq\J_{eb}=\J_2$.
\end{proof}
For a relative strict normal crossings boundary $D=\bigcup_{i\in I}D_i$, each $D_i$ is smooth. We write $M_S(\partial D)$ for $\operatorname{colim}_{\varnothing\neq I}M_S(\bigcap_{i\in I}D_i)$ and for the boundary quotient we write $X/\partial D$ for $\cofib(M_S(\partial D)\to M_S(X))$. For example, a two-component boundary $D=D_1\cup D_2$ gives
\(M_S(\partial D)\cong M_S(D_1)\amalg_{M_S(D_1\cap D_2)}M_S(D_2).\)
\begin{proposition}
For two compactifications $\PP_S^1\times_S\PP_S^1$ and $\PP_S^2$ of $\A_S^2$, there exists a blow-up $B$, such that
\[P_S^{\otimes2}\xleftarrow{\ell_S}J_S\xrightarrow{r_S}Q_S\]
where $P_S^{\otimes2}=(\PP_S^1\times_S\PP_S^1)/\partial(\PP_S^1\times_S\PP_S^1)$, $P_S=\PP_S^1/\infty_S$, $Q_S=\PP_S^2/\PP^1_{\infty,S}$, $J_S=B/\partial B$, and $\ell_S,r_S$ are blow-downs.
\end{proposition}
\begin{proof}
In homogeneous coordinates $[x:y:z]$ on $\PP_S^2$, the boundary is a divisor $\PP^1_\infty=V(z)=\{[x:y:z]\mid z=0\}$. We choose two points $Z_1=[1:0:0]$ and $Z_2=[0:1:0]$ satisfying $z=0$ on $\PP^1_\infty$. Consider the rational map $\PP_S^2\rightarrow\PP_S^1\times_S\PP_S^1$, that is
\[\varphi:[x:y:z]\mapsto([x:z],[y:z])\]
the first factor is undefined at $Z_2=[0:1:0]$ and the second factor is undefined at $Z_1$. Near $Z_1=[1:0:0]$, the rational map becomes
\[(1,y,z)\mapsto([1:z],[y:z])\]
and the graph closure $\Bl_I X$ is given by $[y:z]$. $I$ is the base ideal $(y,z)$. Near $Z_2=[0:1:0]$, the rational map becomes
\[(x,1,z)\mapsto([x:z],[1:z])\]
and the graph closure $\Bl_I X$ is given by $[x:z]$. $I$ is the base ideal $(x,z)$. Since $Z_1\cap Z_2=\varnothing$, the graph closure of $\varphi$ is $B_1=\Bl_{Z_1\amalg Z_2}\PP_S^2$.

The boundary of $\PP^1\times\PP^1$ consists of two divisors $\infty\times\PP^1$, $\PP^1\times\infty$, $D_1\cap D_2=\infty\times\infty$. Conversely, let $[x:z]=[X_0:X_1]$ and $[y:z]=[Y_0:Y_1]$. Consider the rational map
\[\psi:([X_0:X_1],[Y_0:Y_1])\longrightarrow[X_0Y_1:X_1Y_0:X_1Y_1]\]
which comes from $\varphi$. The corner $([1:0],[1:0])=(\infty,\infty)\in\PP^1\times\PP^1$ is the unique indeterminacy locus of the rational map $\psi$. Near the corner, put $u=X_1/X_0$ and $v=Y_1/Y_0$. Then $\psi(u,v)=[v:u:uv]$. Taking affine charts $X_0\neq0$ $Y_0\neq0$ in the two $\PP^1$, $[X_0:X_1]=[1:u]$ and $[Y_0:Y_1]=[1:v]$ yields the corner $u=v=0$. So the base ideal is $(u,v,uv)=(u,v)$. The graph closure is $\Bl_{(u,v)}(\PP^1\times\PP^1)$. Substituting the two charts $v=ua$ $u=vb$ into $[v:u:uv]$ we get $[a:1:ua]$ and $[1:b:vb]$, $B_2=\Bl_{(\infty,\infty)}(\PP^1\times\PP^1)$. Since $\varphi$ and $\psi$ are inverse on their common domain of definition,
\[\Bl_{Z_1\amalg Z_2}\PP_S^2\cong\Bl_{(\infty,\infty)}(\PP_S^1\times_S\PP_S^1)\]
that is, $B_1\cong B_2$ which denoted by $B$.

Therefore, $\partial B$ is a three-branch boundary consisting of the strict transform of infinity and two exceptional divisors $\partial B=\widetilde\PP_\infty^1\cup E_1\cup E_2$. The two blow-down morphisms $B\to\PP_S^1\times_S\PP_S^1$ and $B\to\PP_S^2$ induce $\ell_S:J_S\to P_S\otimes P_S$ and $r_S:J_S\to Q_S$ given by $(\PP_S^1\times_S\PP_S^1)/(\infty_S\times_S\PP_S^1)\cup(\PP_S^1\times_S\infty_S)\cong P_S^1\otimes P_S^1$ and $\PP_S^2/\PP^1_{\infty,S}\cong Q_S$. Hence we obtain the span
\[P_S^{\otimes2}\xleftarrow{\ell_S}J_S\xrightarrow{r_S}Q_S.\]
\end{proof}
\begin{lemma}
Let $b:Y=\Bl_Z X\to X$ be one of the following boundary blow-ups:

(a) $X$ is a smooth relative surface which boundary consists of two transversely intersecting smooth divisors $D_1,D_2\subset X$ $D_1\cap D_2=Z$. Their intersection section $Z$ is the blow-up center.

(b) The boundary is a smooth divisor $D\subset X$, and $Z=\coprod_{i\in I}Z_i\subset D$ is a finite disjoint union of sections.

Then
\[\cofib(Y/\partial Y\longrightarrow X/\partial X)\cong\Delta_S(X,Z)\]
where $\partial Y=\widetilde D\cup E$, $E\subset Y$ is the exceptional divisor.
\end{lemma}
\begin{proof}
(a). The strict transforms $\widetilde D_1,\widetilde D_2\subset Y$ are disjoint, and $\widetilde D_1\cap E\cong Z$, $\widetilde D_2\cap E\cong Z$. Since the blow-up of a Cartier divisor along $Z$ is the identity,
\[M_S(\partial Y)\amalg_{M_S(E)}M_S(Z)\cong M_S(\partial X).\]
(b) The same identity holds. Defining $K_0:=M_S(Y)\amalg_{M_S(E)}M_S(Z)$ yields
\begin{align*}
M_S(Y/\partial Y)&\cong\cofib(M_S(\partial X)\to M_S(Y)\amalg_{M_S(E)}M_S(Z))\\
&\cong\cofib(M_S(\partial X)\to K_0).
\end{align*}
therefore
\[\begin{tikzcd}M_S(\partial X)\arrow[r]\arrow[d,equal]&K_0\arrow[d]\\M_S(\partial X)\arrow[r]&M_S(X)\end{tikzcd}\]
gives
\begin{align*}
\cofib(M_S(Y/\partial Y)\to M_S(X/\partial X))&\cong\cofib(K_0\to M_S(X))\\
&\cong\cofib(M_S(Y)\amalg_{M_S(E)}M_S(Z)\to M_S(X))\\
&\cong\Delta_S(X,Z).
\end{align*}
\end{proof}
\begin{proposition}
$\cofib(\ell_S)\cong D_2(S)$, $\cofib(r_S)\cong D_2(S)\oplus D_2(S)$ so that
\[\Loc^\otimes\{\cofib(\ell_S),\cofib(r_S)\}=\J_2(S).\]
\end{proposition}
\begin{proof}
For the blow-down $\ell_S$, by lemma 3.14.a, the blow-up corner $(\infty,\infty)$ of $B\cong\Bl_{(\infty,\infty)}(\PP_S^1\times_S\PP_S^1)$ gives
\begin{align*}
\cofib(\ell_S)&\cong\Delta_S(\PP_S^1\times_S\PP_S^1,(\infty,\infty))\\
&\cong\Delta_S(\A_S^2,0)\\
&\cong D_2(S)
\end{align*}
on the standard affine neighbourhood $U\cong\A_S^2$.

For the blow-down $r_S$, by lemma 3.14.b, we choose the open cover $U_1=\PP_S^2-Z_2$ $U_2=\PP_S^2-Z_1$, $U_1\cup U_2=\PP_S^2$, $U_1\cap U_2=\PP_S^2-\{Z_1,Z_2\}$, hence the blow-up defects restrict to zero on $U_1\cap U_2$. By \v{C}ech excision $\Delta_S(\PP_S^2,Z_1\sqcup Z_2)\cong\Delta_S(\PP_S^2,Z_1)\oplus\Delta_S(\PP_S^2,Z_2)$. For each $i$, we choose a standard affine neighbourhood $V_i\cong\A_S^2$ of $Z_i$. Zariski excision gives $\Delta_S(\PP_S^2,Z_i)\cong\Delta_S(\A_S^2,0)=D_2(S)$, which yields
\begin{align*}
\cofib(r_S)&\cong\Delta_S(\PP_S^2,Z_1\sqcup Z_2)\\
&\cong D_2(S)\oplus D_2(S).
\end{align*}
So we obtain
\[\Loc^\otimes\{\cofib(\ell_S),\cofib(r_S)\}=\Loc^\otimes\{D_2(S)\}=\J_2(S).\]
\end{proof}
\begin{corollary}
$\mathcal E$ is a stable presentable symmetric monoidal category. Let $F:\C_0(S)\to\mathcal E$ be a colimit-preserving strong symmetric monoidal functor, the following conditions are equivalent:

(i) $F(\ell_S)$ is an equivalence.

(ii) $F(\ell_S)$ and $F(r_S)$ are equivalences.

(iii) $F(D_2(S))\cong0$.

(iv) $F$ sends $\sq_{\mathrm{ele}}$ to $M_S(\sq_{\mathrm{ele}})_\ps$.
\end{corollary}
\begin{proof}
By proposition 3.15, since $F$ is exact, that is,
\(\cofib(F(\ell_S))\cong F(\cofib(\ell_S))\cong F(D_2(S)),\)
thus (i)$\Leftrightarrow$(iii). Then by
\begin{align*}
\cofib(F(r_S))&\cong F(\cofib(r_S))\\
&\cong F(D_2(S)\oplus D_2(S))\\
&\cong F(D_2(S))\oplus F(D_2(S))
\end{align*}
we get (ii)$\Leftrightarrow$(iii).

By theorem 3.11 and proposition 3.8, (iii)$\Leftrightarrow$(iv).
\end{proof}
\begin{proposition}
Let $\C_2(S)=\C_0(S)/\J_2(S)$. The category $\C_2$ is a stable presentable pullback formalism.
\end{proposition}
\begin{proof}
For every $f:T\to S$, there is
\[f^*D_2(S)\cong f^*s^*D_2(B)\cong(s\circ f)^*D_2(B)\cong D_2(T)\]
where $s:S\to B=\Spec\Z$ is the structure morphism. This gives
\[f^*\J_2(S)\subseteq\J_2(T)\]
and therefore the pullback descends to the quotient categories.

For every $p:T\to S$ with $p\in\Pclass$, we have
\[p_\#(D_2(T)\otimes E)\cong p_\#(p^*D_2(S)\otimes E)\cong D_2(S)\otimes p_\#E\in\J_2(S)\]
which gives
\[p_\#(\J_2(T))\subseteq\J_2(S)\]
and therefore $p_\#$ also descends to the quotient categories.

The adjunction $p_\#\dashv p^*$ and its unit, counit, triangle identities, $\Pclass$-bc and $\Pclass$-pf all descend to the quotient categories.

Consider $D_2(S)\otimes G_i$ $i\in I$. Then $\J_2(S)=\Loc^\otimes\{D_2(S)\otimes G_i\}_{i\in I}$ is a symmetric monoidal localizing tensor ideal whose localization universal property is compatible with descended functors and coherence [Lur17 \S1.2]. The quotient category $\C_0(S)\to\C_2(S)$ is a presentable symmetric monoidal category.
\end{proof}
\begin{definition}[$P$-inversion]
Let $P_B$ denote the image of $\PP_B^1/\infty_B$ in $\C_2(B)$. Define
\[\mathcal R_2(S):=\C_2(S)\otimes_{\C_2(B)}\C_2(B)[P_B^{-1}]\]
$\C_2(S)\otimes_{\C_2(B)}\cdot$ is the scalar extension of presentable module categories.
\end{definition}
\begin{proposition}
$\mathcal R_2(S)\cong\C_2(S)[P_S^{-1}]$, and it constitutes a pullback formalism.
\end{proposition}
\begin{proof}
The $s^*P_B=s^*\cofib(M_B(\infty_B)\to M_B(\PP_B^1))\cong\cofib(s^*M_B(\infty_B)\to s^*M_B(\PP_B^1))\cong\cofib(M_S(\infty_S)\to M_S(\PP_S^1))=P_S$, where $s:S\to B$. By definition 3.18,
\begin{align*}
\mathcal R_2(S)&\cong\C_2(S)[(s^*P_B)^{-1}]\cong\C_2(S)[P_S^{-1}]
\end{align*}
proves the categorical equivalence, and they are both compatible with $f^*$
and $p_\#$, hence with the induced pullback formalism.
\end{proof}
\begin{proposition}[Universal property of mapping space]
There is an equivalence
\[\Map_{\mathrm{PF}}(\mathcal R_2,\mathcal E)\cong\Map_{\mathrm{PF}}(\C_0,\mathcal E)_{F(D_2)\cong0,\,F(P)\in\mathcal E(B)^\otimes}.\]
where $\mathcal E(B)^\otimes$ denotes the full subcategory of tensor-invertible objects.
\end{proposition}
\begin{proof}
For a colimit-preserving strong symmetric monoidal functor $F$, we have $F(D_2\otimes E)\cong F(D_2)\otimes F(E)\cong0$, thus $\Loc^\otimes\{D_2\}$ is sent to zero. And by $P\otimes P^{-1}\cong1$, we have $F(P)\otimes F(P^{-1})\cong F(1)\cong1$. Thus $F(P)$ must be tensor invertible. Finally two universal properties of localizations yield the result.
\end{proof}
We write the non-$\A^1$-invariant category
\[\mathrm{MS}^{\Nis}(S):=(\C_0(S)/\J_{eb}(S))[P_S^{-1}]\]
which is obtained by imposing Nisnevich descent, blow-up relations and $P$-inversion, while [AHI24a] denoted the Zariski descent version as $\mathrm{MS}(S)$.
\begin{proposition}[Rank two presentation]
Let
\(\mathcal R_{br}=(\C_0/\J_{br})[P^{-1}], \J_{br}(S):=\Loc^\otimes\{\cofib(\ell_S),\cofib(r_S)\},\)
then
\[\mathcal R_{br}\cong\mathcal R_2\cong\mathrm{MS}^{\Nis}.\]
This equivalence also holds for the corresponding quotient formalisms before inverting $P$.
\end{proposition}
\begin{proof}
By proposition 3.15, $\cofib(\ell_S)\cong D_2(S)$, $\cofib(r_S)\cong D_2(S)\oplus D_2(S)$. Hence $\J_{br}(S)=\Loc^\otimes\{D_2(S),D_2(S)\oplus D_2(S)\}$, $D_2\oplus D_2=\cofib(D_2[-1]\xrightarrow{0}D_2)$. $D_2\in\J$ then $D_2\oplus D_2\in\J$, therefore
\[\J_{br}(S)=\Loc^\otimes\{D_2(S)\}=\J_2(S).\]
By theorem 3.11, $\J_2(S)=\Loc^\otimes\{D_2(S)\}=\Loc^\otimes\{D_n(S)\mid n\geq1\}=\J_{eb}(S)$, we get
\[\J_{br}(S)=\J_2(S)=\J_{eb}(S).\]
By proposition 3.8, the universal property of stable presentable symmetric monoidal category quotient
\[\begin{tikzcd}\C\arrow[r,"F"]\arrow[d]&\mathcal E\\\C/\J\arrow[ur,"\overline F"']&\end{tikzcd}\]
Consequently, $\C_0(S)/\J_{br}(S)\cong\C_0(S)/\J_2(S)\cong\C_0(S)/\J_{eb}(S)$. It is also compatible with pullbacks
\[\begin{tikzcd}\C_{br}(S)\arrow[r,"\sim","\Phi_S"']\arrow[d,"f^*"']&\C_2(S)\arrow[d,"f^*"]\\\C_{br}(T)\arrow[r,"\sim","\Phi_T"']&\C_2(T)\end{tikzcd},\]
pushforwards and $\Pclass$-pf
\[\Phi_S\circ p_\#\cong p_\#\circ\Phi_T.\]
so the equivalences descend to pullback formalisms.

By proposition 3.19
\[\mathcal R_{br}\cong(\C_0/\J_{br})[P^{-1}]\cong(\C_0/\J_2)[P^{-1}]\cong(\C_0/\J_{eb})[P^{-1}]\cong\mathrm{MS}^{\Nis}.\]
\end{proof}
\begin{remark}
$\mathcal R_{br}\cong\mathcal R_2\cong\mathrm{MS}^{\Nis}$ can be generalized to the closure of relations.
\end{remark}

\section{$\A^1$-localization as stabilization}
In order to construct $\infty_S\subset U\subset\PP_S^1$, we choose affine charts $U=\PP_S^1-\{0\}$ $V=\PP_S^1-\{\infty\}$ $U\cap V\cong\mathbb G_{m,S}$, then choose the coordinate such that $\infty\in\PP_S^1$ corresponds to $0\in\A_S^1$ on $U$.
\begin{definition}[Comparison triangle]
Define the objects $H_S=\A_S^1/0_S\cong U/\infty_S$, $P_S=\PP_S^1/\infty_S$ and $T_S=\A_S^1/\mathbb G_{m,S}$. Then $\infty\subset U\subset\PP^1$ induces a morphism $a_S:H_S\to P_S$ $\cofib(a_S)\cong\PP_S^1/U\cong V/(U\cap V)\cong\A_S^1/\mathbb G_{m,S}\cong T_S$. We therefore construct a quotient triangle
\[H_S\xrightarrow{a_S}P_S\xrightarrow{c_S}T_S\longrightarrow\Sigma H_S\]
in $\C_0$ by $\infty_S\subset U\subset\PP_S^1$.
\end{definition}
\begin{proposition}
The morphism $a_S:H_S\to P_S$ is nullhomotopic in $\mathcal R_2(S)$, that is
\[T_S\cong P_S\oplus\Sigma H_S.\]
\end{proposition}
\begin{proof}
In order to prove $a_S\cong0$ in $\mathcal R_2(S)$, we import [AHI24a, Corollary 4.11]. By proposition 3.21 the argument can be carried out in $\mathrm{MS}^{\Nis}$. By the
corollary we import, the inclusion of the affine chart $j:\A_S^1\hookrightarrow\PP_S^1$ $\cong\mathrm{const}_\infty$ in $\mathrm{MS}$, and preserves the base point $\infty_S$. This also holds in the Nisnevich localization $\mathrm{MS}^{\Nis}$.

Applying the projective coordinate transformation $\sigma:\PP_S^1\to\PP_S^1$ satisfying $\sigma(0)=\infty$ and $\sigma(\infty)=0$, we convert the coordinate into another affine chart $U=\PP^1-\{0\}$. The above property becomes
\[\begin{tikzcd}U\arrow[r,hook,"j"]&\PP_S^1\\\infty_S\arrow[u]\arrow[r,"\mathrm{id}"]&\infty_S\arrow[u]\end{tikzcd}\]
so $j:U\hookrightarrow\PP_S^1\cong\mathrm{const}_\infty$ and this homotopy preserves the base point $\infty_S$. Taking reduced cofibers with respect to $\infty_S$, the inclusion $U/\infty_S\to\PP_S^1/\infty_S$ which is $a_S:H_S\to P_S$ by $\mathrm{const}_{\infty_S}\mapsto0$ yields
\[a_S\cong0.\]
Since a stable category has $\cofib(0:A\to B)\cong B\oplus\Sigma A$, we get $\cofib(0:H_S\to P_S)\cong P_S\oplus\Sigma H_S\cong T_S\cong\cofib(a_S)$, which yields
\[T_S\cong P_S\oplus\Sigma H_S\text{ in }\mathcal R_2(S).\]
\end{proof}
\begin{lemma}
Let $\mathcal E$ be an idempotent-complete stable symmetric monoidal $\infty$-category whose tensor product preserves finite colimits. Suppose $L\in\mathcal E$ is tensor invertible and $L\cong\one\oplus X$, then $X\cong0$.
\end{lemma}
\begin{proof}
Let $e\in\pi_0\End_{\mathcal E}(L)$ $L\cong\one\oplus X$ define the projection $e:L\to L$, so $e$ is an idempotent such that $\operatorname{im}(e)\cong\one$. Since $L$ is tensor-invertible $L\otimes L^{-1}\cong\one$, we get $\End(\one)\xrightarrow{\sim}\End(L)$, by $u\mapsto u\otimes\mathrm{id}_L$, $u\in\pi_0\End(\one)$, then
\[\pi_0\End(\one)\xrightarrow{\sim}\pi_0\End(L)\]
on $\pi_0$.

Set $v=1-u$, $v$ corresponds to $1-e$. On $\one\subset L$, $ve=(1-e)e=0$, so its action on $\one\cong\operatorname{im}(e)$ is zero, and hence $v=0$, which yields $u=1$ and $e=\mathrm{id}_L$. It follows that the projection $1-e$ is $\mathrm{id}_X$ on $L\cong\one\oplus X$. By $e=\mathrm{id}_L$ we obtain $1-e=\mathrm{id}_X=0$ so that $X\cong0$.
\end{proof}
\begin{lemma}
Let $F:\mathcal R_2(S)\to\mathcal E$ be an exact strong symmetric monoidal functor between presentable stable symmetric monoidal $\infty$-categories. The
following are equivalent:

(i) $F(H_S)\cong0$.

(ii) $F(c_S)$ is an equivalence.

(iii) $F(T_S)$ is tensor-invertible.
\end{lemma}
\begin{proof}
(i)$\Rightarrow$(ii): From the exact triangle $H_S\xrightarrow{a_S}P_S\xrightarrow{c_S}T_S\to\Sigma H$ and the exactness of $F$, we obtain the exact triangle
\[F(H_S)\xrightarrow{F(a_S)}F(P_S)\xrightarrow{F(c_S)}F(T_S)\longrightarrow\Sigma F(H_S)\]
Since the cofiber of $F(c_S)$ namely $\Sigma F(H_S)$ vanishes, $F(c_S)$ is an equivalence.

(ii)$\Rightarrow$(iii): Because $F(P_S)$ is tensor invertible in $\mathcal E$, if $F(c_S):F(P_S)\xrightarrow{\sim}F(T_S)$, then
\[F(T_S)\cong F(P_S)\]
hence $F(T_S)$ is tensor invertible.

(iii)$\Rightarrow$(i): Assume that $F(T_S)$ is tensor invertible. By Proposition 4.2, $F(T_S)\cong F(P_S)\oplus\Sigma F(H_S)$, we have
\[F(T_S)\otimes F(P_S)^{-1}\cong\one\oplus\Sigma F(H_S)\otimes F(P_S)^{-1}.\]
The left-hand side is invertible, and for the right-hand side $\one\oplus X$, $X=\Sigma F(H_S)\otimes F(P_S)^{-1}$, by lemma 4.3, $X=0$ and $\Sigma F(H_S)\otimes F(P_S)^{-1}\cong0$. Since $F(P_S)^{-1}$ is invertible, it follows that
\[F(H_S)\cong0.\]
Finally, (i)$\Leftrightarrow$(ii)$\Leftrightarrow$(iii).
\end{proof}
\begin{theorem}[Unification]
There are canonical equivalences of universal conditions:
\[\mathcal R_2(S)/\Loc^\otimes\{H_S\}\cong\mathcal R_2(S)[c_S^{-1}]\cong\mathcal R_2(S)[T_S^{-1}].\]
\end{theorem}
\begin{proof}
This follows immediately from Lemma 4.4, since they satisfy the same universal property.
\end{proof}
\begin{theorem}
There is a canonical equivalence of pullback formalisms
\[\mathcal R_2/\langle H\rangle\cong\mathcal L_{\A^1}\mathcal R_2\cong\mathcal{SH}.\]
It is also able to recover $\mathcal{SH}$ by inverting $c$ or by tensor-invertibility of $T$.
\end{theorem}
\begin{proof}
By $H_S=\cofib(M_S(0_S)\to M_S(\A_S^1))$, the $M_S(\A_S^1)\to\one_S$ induced by $\A_S^1\to S$ becomes a retraction, thus
\[H_S\cong0\Longleftrightarrow M_S(\A_S^1)\xrightarrow{\sim}\one_S.\]
$\forall X\in\Sm_S$, $M_S(X\times_S\A_S^1)\xrightarrow{\sim}M_S(X)$. Since $M_S(X)\otimes H_S\cong\cofib(M_S(X)\otimes M_S(0_S)\to M_S(X)\otimes M_S(\A_S^1))$ and $M_S(X)\otimes M_S(\A_S^1)\cong M_S(X\times_S\A_S^1)$, $M_S(X)\otimes M_S(0_S)\cong M_S(X)$ gives
\[M_S(X)\otimes H_S\cong\cofib(M_S(X)\to M_S(X\times_S\A_S^1)).\]
Our goal is to verify that $D_2=0$ already holds in $\mathcal{SH}$, which means that changing the order of imposing $\A^1$-invariance and $D_2=0$ introduces no additional elementary blow-up relations.

$\Bl_{0_S}\A_S^2\cong\operatorname{Tot}(\mathcal O_{\PP_S^1}(-1))$, with exceptional divisor $E\cong\PP_S^1$. In an $\A^1$-invariant theory, the projection of the line bundle $\Bl_{0_S}\A_S^2\to\PP_S^1$ Zariski-locally gives  $M_S(E)\xrightarrow{\sim}M_S(\Bl_{0_S}\A_S^2)$ $E\rightarrow\Bl_{0_S}\A_S^2$ is the zero section, and likewise
\[M_S(S)\xrightarrow{\sim}M_S(\A_S^2)\]
the blow-up square
\[\begin{tikzcd}E\arrow[r]\arrow[d]&\Bl_{0_S}\A_S^2\arrow[d]\\S\arrow[r]&\A^2\end{tikzcd}\]
is therefore a pushout. This proves that
\[D_2(S)\cong0\]
and the equivalence
\[\mathcal R_2/\langle H\rangle\cong\mathcal L_{\A^1}\mathcal R_2\cong\mathcal{SH}\]
is compatible with the pullback formalism.
\end{proof}

\section{Initiality and the six-functor formalism}
We assume that $\R, \E$ are pullback formalisms. For a morphism $p:Y\to X$, the Thom twist is compatible with pullback and $\Pclass$-pf.
\begin{definition}
For a smooth morphism $p:Y\to X$, denote
\[p_!:=p_\#\Sigma^{-\Omega_p}.\]
If $p$ is projective, we additionally specify $\alpha_p:p_!\iso p_*$ which is required to be: 

(1) compatible with composition;

(2) compatible with base change;

(3) the identity comparison on identity morphisms.

We define the trace of $p$ as
\[\tr_p:=\delta_p\circ p^*\alpha_p,\quad\text{that is}\quad
\tr_p:p^*p_!\xrightarrow{p^*\alpha_p}p^*p_*\xrightarrow{\delta_p}\id,\]
where $\delta_p:=p^*p_*\to\id$ is the counit of the adjunction $p^*\dashv p_*$.
\end{definition}
We then assume that $F:\R\to\E$ satisfies:

(1) $F$ preserves the pushforward $F_Xp_\#^\R\iso p_\#^\E F_Y$ and the Thom twist $F_Y\Sigma^{-\Omega_p,\R}\iso\Sigma^{-\Omega_p,\E}F_Y$ (indeed $F$ preserves the smooth exceptional pushforward $F_Xp_!^\R=F_Xp_\#^\R\Sigma^{-\Omega_p,\R}\iso p_!^\E F_Y$). Its adjunctions and exchange transformations both have compatible module structures.

(2) (Endpoint-invariance) Denote the ring $A(Z):=\pi_0\End_{\E(Z)}(\one_Z)$. Pullback maps $0^*,\infty^*:A(\PP_Z^1)\to A(Z)$ for trivial projective-line bundle sections $0,\infty:Z\to\PP_Z^1$ are equal $0^*=\infty^*$.

(3) For an arbitrary vector bundle $V/Z$, there exists a flag bundle $h:H\to Z$ such that: \textcircled{1} the filtration of the pullback bundle $h^*V$ admits only rank 1 or 2 successive quotients; \textcircled{2} pullback $h^*:A(Z)\to A(H)$ is injective.

In order to show that
\[F_Xp_*^\R\longrightarrow p_*^\E F_Y\]
is an equivalence, we study the trace obstruction class $b_p(F)\in A(Y)$
and further show that this obstruction class can be reduced to low-codimension conditions after proposition 5.2.
\begin{proposition}
For every smooth projective morphism $p:Y\to X$, the obstruction $b_p(F)=1\in A(Y)$ if and only if $F$ preserves the trace on all coefficients for $p$. For a cartesian square
\[\begin{tikzcd}Y'\arrow[r,"u"]\arrow[d,"p'"']&Y\arrow[d,"p"]\\X'\arrow[r]&X\end{tikzcd}\]
we have $b_{p'}=u^*b_p$. For the identity morphism, $b_{\id}=1$ and for smooth projective morphisms $Y\xrightarrow p X\xrightarrow q B$, $b_{qp}=b_p\cdot p^*b_q$.
\end{proposition}
\begin{proof}
Write $F_Xp_!^\R\iso p_!^\E F_Y$ as $c_p$. Taking the right mate of $(p^\E)^*F_X\iso F_Y(p^\R)^*$ yields $\beta_p:F_Xp_*^\R\to p_*^\E F_Y$.

By $\alpha_p$,
\[\theta_p:F_Xp_*^\R\xrightarrow{F_X((\alpha_p^\R)^{-1})}F_Xp_!^\R\xrightarrow{c_p}p_!^\E F_Y\xrightarrow{\alpha_p^\E F_Y}p_*^\E F_Y\]
is an equivalence. We hope that the diagram commutes
\[\begin{tikzcd}
F_Xp_*^\R\arrow[r,"\beta_p"]\arrow[d,"F(\alpha^\R)^{-1}"']&p_*^\E F_Y\\
F_Xp_!^\R\arrow[r,"\sim","c_p"']&p_!^\E F_Y\arrow[u,"\alpha^\E F"']
\end{tikzcd}\]
that is, $[\beta_p]=[\theta_p]$.

(i) $F$ preserves the trace $\tr_p\Longleftrightarrow[\beta_p]=[\theta_p]$.

$[\beta_p]=[\theta_p]$ is equivalent to $[\beta_p\circ F_X\alpha_p^\R]=[(\alpha_p^\E F_Y)\circ c_p]$. By $(p^\E)^*\dashv p_*^\E$, the diagram commutes
\[\begin{tikzcd}
&(p^\E)^*F_Xp_!^\R\arrow[dl,"\text{pullback exchange}"']\arrow[dr,"p^*c_p"]&\\
F_Y(p^\R)^*p_!^\R\arrow[dr,"F(\tr^\R)"']&&(p^\E)^*p_!^\E F_Y\arrow[dl,"\tr^\E F"]\\
&F_Y&
\end{tikzcd}\]
(ii) $b_p(F)=1\Longleftrightarrow F$ preserves the trace $\tr_p$.

Taking the mate of $\beta_p,\theta_p:F_Xp_*^\R\to p_*^\E F_Y$, we get $(p^\E)^*F_X\to F_Y(p^\R)^*$ by identifying the sources and targets of these two functors. $\beta_p$ now corresponds to the identity transformation, while $\theta_p$ corresponds to a $\R(X)$-module natural endomorphism
\[H_p:F_Y(p^\R)^*\longrightarrow F_Y(p^\R)^*.\]
For arbitrary $K\in\R(X)$, $F_Y(p^\R)^*(\one_X)\cong\one_Y$ gives $[H_p(\one_X)]\in A(Y)$, define $b_p:=[H_p(\one_X)]$, when $b_p=1$,
\[[\beta_p]=[\theta_p].\]
(iii) To study the relation between $b_p$ and base-change, identity and composition, we define
\[t_p^\R:=(\alpha_p^\R)^{-1}\eta_p^\R,\quad
t_p^\R:\one_X\xrightarrow{\eta_p^\R}p_*^\R\one_Y\xrightarrow{(\alpha_p^\R)^{-1}}p_!^\R\one_Y\]
\[h_p:=c_p F_X(t_p^\R),\quad
h_p:\one_X\iso F_X(\one_X)\xrightarrow{F_X(t_p^\R)}F_Xp_!^\R\one_Y\xrightarrow{c_p}p_!^\E F_Y(\one_Y)\iso p_!^\E\one_Y.\]
Thus we have
\[\alpha_p^\E h_p:\one_X\xrightarrow{h_p}p_!^\E\one_Y\xrightarrow{\alpha_p^\E}p_*^\E\one_Y,\]\[
\begin{aligned}\alpha_p^\E h_p&:\alpha_p^\E\circ c_p\circ F_X((\alpha_p^\R)^{-1})\circ F_X(\eta_p^\R(\one_X))=\theta_p(\one_Y)\circ F_X(\eta_p^\R(\one_X))
\end{aligned}\]
which corresponds to an endomorphism $\one_Y\to\one_Y$ whose homotopy class is $b_p$,
\[b_p(F)=[\delta_p^\E(\one_Y)\circ(p^\E)^*(\alpha_p^\E h_p)].\]
For base change, $\alpha_{p'}^\E h_{p'}:\one_{X'}\to p'_*{}^\E\one_{Y'}$, which yields $b_{p'}=u^*b_p$.

Hence $(\id_X)_!=\id=\alpha_{\id}$, $t_{\id}=h_{\id}=\id_{\one_X}$, which yields $b_{\id}=[\id_{\one_X}]=1$.

For composition, by
\[t_{qp}^\R:=q_!^\R(t_p^\R)\circ t_q^\R,\quad t_{qp}^\R:\one_B\xrightarrow{t_q^\R}q_!^\R\one_X\xrightarrow{q_!^\R(t_p^\R)}q_!^\R p_!^\R\one_Y\iso(qp)_!^\R\one_Y\]
we obtain $b_{qp}=b_p\cdot p^*b_q$.
\end{proof}

\begin{definition}
Given a triangle
\[\begin{tikzcd}D\arrow[rr,"i"]\arrow[dr,"g"']&&W\arrow[dl,"f"]\\&B&\end{tikzcd}\quad g=f\circ i\]
in which $f,g$ are smooth projective, we define
\[G^\alpha_{f,i}:f_!\one_W\xrightarrow{\alpha_f}f_*\one_W\xrightarrow{f_*\eta_i}g_*\one_D\xrightarrow{\alpha_g^{-1}}g_!\one_D\]
where $\eta_i:\id\to i_*i^*$ is the unit of the adjunction $i^*\dashv i_*$.
\end{definition}
\begin{lemma}
If $F$ preserves $G^\alpha_{f,i}$, then $i^*b_f=b_g$. Conversely, if $F$ preserves all smooth projective traces, then it preserves all $G^\alpha_{f,i}$.
\end{lemma}
\begin{proof}
"$\Rightarrow$": By definition 5.3
\[G^{\alpha,\R}_{f,i}\circ t_f^\R:\one_B\xrightarrow{\eta_f}f_*\one_W\xrightarrow{f_*\eta_i}g_*\one_D\xrightarrow{\alpha_g^{-1}}g_!\one_D,\]
which is
\[t_g^\R:\one_B\xrightarrow{\eta_g}g_*\one_D\xrightarrow{\alpha_g^{-1}}g_!\one_D.\]
If $F$ preserves $G^\alpha_{f,i}$, $[F_B(G^{\alpha,\R}_{f,i})]=[G^{\alpha,\E}_{f,i}]$ gives $G^{\alpha,\E}_{f,i}\circ h_f=h_g$. Composing both sides with $\alpha_g^\E$ yields $f_*^\E\eta_i^\E\circ\alpha_f^\E h_f=\alpha_g^\E h_g$. Taking adjoints, the diagram commutes
\[\begin{tikzcd}[column sep=huge]
\operatorname{Hom}_{\E(B)}(\one_B,f_*\one_W)\arrow[r,"{(f_*\eta_i)\circ-}"]\arrow[d,"\sim"']&\operatorname{Hom}_{\E(B)}(\one_B,g_*\one_D)\arrow[d,"\sim"]\\A(W)\arrow[r,"i^*"]&A(D)
\end{tikzcd}\]
hence $i^*b_f=b_g=b_{fi}$.

"$\Leftarrow$": This is equivalent to "$[\beta_p]=[\theta_p]\Rightarrow F$ preserves $G$". The commutative diagram
\[\begin{tikzcd}[column sep=huge]
F_B(f_*^\R\one_W)\arrow[r,"F_B(f_*^\R\eta_i^\R)"]\arrow[d,"\beta_f"']&F_B(g_*^\R\one_D)\arrow[d,"\beta_g"]\\
f_*^\E\one_W\arrow[r,"f_*^\E\eta_i^\E"]&g_*^\E\one_D
\end{tikzcd}\]
yields $c_g\circ F_B(G^{\alpha,\R}_{f,i})\cong G^{\alpha,\E}_{f,i}\circ c_f$. Hence $F$ preserves all $G^\alpha_{f,i}$.
\end{proof}
\begin{definition}
For a vector bundle $V\to Z$, write the projection $\pi_V:\PP_Z(\mathcal O\oplus V)\to Z$ and the trivial line section $s_V:Z\to\PP_Z(\mathcal O\oplus V)$, define
\[e(V):=s_V^*b_{\pi_V}\in A(Z).\]
$e(V)$ commutes with pullback and $e(0)=1$.
\end{definition}
\begin{lemma}
If $F$ preserves all codimension 1 $G^\alpha_{f,i}$, then every smooth-projective morphism $p:Y\to X$ admits
\[b_p=e(T_p)\]
where $e(T_p)$ is the $e$-class of the tangent bundle $T_{Y/X}$.
\end{lemma}
\begin{proof}
Let $W:=Y\times_X Y$. Taking the first projection $\mathrm{pr}_1:W\to Y$, we can construct the diagonal section $\Delta:Y\to W$, $y\mapsto(y,y)$, $\mathrm{pr}_1\circ\Delta=\mathrm{pr}_2\circ\Delta=\id_Y$. Take
\[M:=\Bl_{\Delta(Y)\times0}(W\times\PP^1)\]
and define $b_{M/Y}\in A(M)$ for a smooth projective morphism $M\to Y$.

There are two smooth Cartier divisors: $W_\infty\cong W$ and the exceptional divisor $E\cong\PP_Y(\mathcal O\oplus T_p)$, whose inclusions are $j_\infty:W_\infty\hookrightarrow M$ and $j_E:E\hookrightarrow M$, respectively.

We construct
\[\lambda:Y\times\PP^1\to M\]
by $\Delta\times\id_{\PP^1}:Y\times\PP^1\to W\times\PP^1$ to show the relation of two subspaces. The pullback ideal of the center $\Delta(Y)\times0$ is $(\Delta\times\id)^{-1}I_{\Delta(Y)\times0}\cdot\mathcal O_{Y\times\PP^1}=I_{Y\times0}$. Because $Y\times0\to Y\times\PP^1$ is a Cartier divisor, the pullback ideal is invertible. Hence $\lambda$ is the unique lift
\[\begin{tikzcd}Y\times\PP^1\arrow[r,"\lambda"]\arrow[dr,"\Delta\times\id"']&M\arrow[d]\\&W\times\PP^1\end{tikzcd}\]
$\lambda_\infty=j_\infty\circ\Delta:Y\to W_\infty\to M$ and $\lambda_0=j_E\circ s_{T_p}$, $s_{T_p}:Y\to E$.
\[\begin{tikzcd}&Y\times\PP^1\arrow[dl]\arrow[dd,"\lambda"]\arrow[dr]&\\W_\infty\arrow[dr,"j_\infty"']&&E\arrow[dl,"j_E"]\\&M&\end{tikzcd}\]
By endpoint equality, $0^*\lambda^*b_{M/Y}=\infty^*\lambda^*b_{M/Y}$, so $\lambda_0^*=0^*\lambda^*$ and $\lambda_\infty^*=\infty^*\lambda^*$, which yields
\[s_{T_p}^*j_E^*b_{M/Y}=\Delta^*j_\infty^*b_{M/Y}.\]
By lemma 5.4, $j_\infty^*b_{M/Y}=b_{W_\infty/Y}=b_{W/Y}$ and $j_E^*b_{M/Y}=b_{E/Y}$. Substituting this into the above formula gives
\[\Delta^*b_{W/Y}=s_{T_p}^*b_{E/Y}.\]
By proposition 5.2, $b_{W/Y}=b_{\mathrm{pr}_1}=\mathrm{pr}_2^*b_p$, the left side $\Delta^*b_{W/Y}=(\mathrm{pr}_2\circ\Delta)^*b_p=\id_Y^*b_p=b_p$, and for the right side, by definition 5.5 and $\pi_{T_p}:\PP_Y(\mathcal O\oplus T_p)\to Y$, $e(T_p)=s_{T_p}^*b_{\pi_{T_p}}=s_{T_p}^*b_{E/Y}$. Finally,
\[b_p=e(T_p).\]
\end{proof}
\begin{lemma}
If $F$ preserves all codimension 1 and codimension 2 $G^\alpha_{f,i}$, then for every vector bundle $V\to Z$,
\[e(V)=1.\]
\end{lemma}
\begin{proof}
Take the flag bundle $h:H\to Z$ of an arbitrary high-rank vector bundle $V\to Z$, on which $h^*V$ admits a filtration
\[0=V_0\subset V_1\subset V_2\subset\cdots\subset V_m=h^*V\]
and $\mathrm{rk}(V_j/V_{j-1})\in\{1,2\}$, $m\leq n$.

The projectivization of $V_0\subset V_1\subset\cdots\subset V_m$ is $P_j:=\PP_H(\mathcal O\oplus V_j)$, and each inclusion $i_j:P_{j-1}\hookrightarrow P_j$ of $\mathcal O\oplus V_{j-1}\subset\mathcal O\oplus V_j$ also has $\operatorname{codim}_{P_j}P_{j-1}=\mathrm{rk}(V_j/V_{j-1})$.

Take the triangle $P_{j-1}\xhookrightarrow{i_j}P_j\xrightarrow{\pi_j}H$ of each inclusion. Because $F$ preserves $G^\alpha_{\pi_j,i_j}$, lemma 5.4 $i^*b_f=b_{fi}$ yields
\[i_j^*b_{P_j/H}=b_{P_{j-1}/H}.\]
The $H=P_0\hookrightarrow P_m$ is determined by $\mathcal O\hookrightarrow\mathcal O\oplus V_m=\mathcal O\oplus h^*V$, that is, $s_{h^*V}:H\hookrightarrow\PP_H(\mathcal O\oplus h^*V)=P_m$, which therefore gives
\[e(h^*V)=s_{h^*V}^*b_{P_m/H}=b_{P_0/H}=b_{\id_H}=1=h^*e(V).\]
$h^*:A(Z)\hookrightarrow A(H)$ is injective, hence
\[e(V)=1.\]
\end{proof}
\begin{theorem}
The following conditions are equivalent:

(i) $F$ preserves the traces $\tr_p$ of all smooth
projective morphisms $p:Y\to X$.

(ii) $F$ preserves $G^\alpha_{f,i}$ for every
regular closed immersion $i:D\hookrightarrow W$
of codimension one or two such that $f$ and
$f\circ i$ are smooth projective.

Under these equivalent conditions, the canonical
exchange map
\[
\beta_p:F_Xp_*^\R\longrightarrow p_*^\E F_Y
\]
is an equivalence for every smooth projective
morphism $p:Y\to X$.
\end{theorem}
\begin{proof}
(i)$\Rightarrow$(ii) By lemma 5.4.

(ii)$\Rightarrow$(i) By lemma 5.6 and lemma 5.7, $b_p=e(T_p)=1$.

By proposition 5.2, $b_p=1\Longleftrightarrow F$ preserves $\tr_p\Longleftrightarrow[\beta_p]=[\theta_p]$, which yields
\[\beta_p:F_Xp_*^\R\iso p_*^\E F_Y.\]
\end{proof}

We now relate the rank 2 presentation of Section 3 and the above low-codimension criterion. We denote the normal bundle $\nu_i$ and conormal bundle $N_i=\mathcal I_i/\mathcal I_i^2$ for a smooth closed pair $i:Z\hookrightarrow X$, and index the Thom twists by the conormal sheaf, so the Thom object is denoted as
\[\Th_Z(N_i)=\PP_Z(\mathcal O\oplus\nu_i)/\PP_Z(\nu_i).\]
\newcommand{\K}{\mathcal K}
\newcommand{\fib}{\operatorname{fib}}
\begin{definition}
Let $i:Z\hookrightarrow X$ be a smooth closed pair over $S$. Write the deformation space of the blow-up $Z$ at $0$ as $B_i:=\Bl_{Z\times0}(X\times\PP^1)$. The parameter zero section gives the morphism of the blow-up squares
\[\begin{tikzcd}[row sep=small,column sep=small]
\bullet\arrow[rr]\arrow[dd]\arrow[dr]&&\bullet\arrow[dd]\arrow[dr]&\\
&\bullet\arrow[rr,crossing over]\arrow[dd]&&\bullet\arrow[dd]\\
\bullet\arrow[rr]\arrow[dr]&&\bullet\arrow[dr]&\\
&\bullet\arrow[rr]&&\bullet
\end{tikzcd}\]
Taking the cofiber of these vertices gives the commutative square
\[\begin{tikzcd}
\Th_Z(N_i)\arrow[r]\arrow[d]&Q_i=B_i/\Bl_Z X\arrow[d,"q_i"]\\
0\arrow[r]&L_X=(X\times\PP^1)/(X\times0)
\end{tikzcd}\]
where $q_i$ is induced by the blowdown, $Q_i$ is the blow-up deformation, $0$ is given by $Z\cong Z\times0$, and $\Th_Z(N_i)$ is the Thom object of the exceptional divisor quotient. This commutative square induces a comparison
\[\kappa_i:\Th_Z(N_i)\longrightarrow\fib(q_i).\]
If $\kappa_i$ is an equivalence, the compactified Thom sequence of $i$
\[\Th_Z(N_i)\longrightarrow Q_i\xrightarrow{q_i}L_X\]
becomes an exact sequence.
\end{definition}
\begin{lemma}
The standard Cartier zero section $i_0:0_S\to\A_S^1$ gives a canonical equivalence
\[\Sigma\cofib(\kappa_{i_0})\cong D_2(S)\]
in $\C_0(S)$.
\end{lemma}
\begin{proof}
By definition 5.9, we can take the cofiber of the cube via
\[\begin{aligned}
\Sigma\cofib(\kappa_i)&\cong\cofib(\cofib(\Th_Z(N_i)\to Q_i)\to L_X)\\
&\cong\cofib(\Delta_S(X,Z)\to\Delta_S(X\times\PP^1,Z\times0)).
\end{aligned}\]
$i=i_0$, gives
\[\Delta_S(\A_S^1\times\PP^1,0_S\times0)\cong\Delta_S(\A_S^2,0_S)\cong D_2(S),\]
thus
\[\Sigma\cofib(\kappa_{i_0})\cong D_2(S).\]
\end{proof}
\begin{corollary}
Let $\Phi:\C_0(S)\to\E$ be the colimit-preserving symmetric monoidal functor where $\E$ is stable, then the following conditions are equivalent:

(i) $\Phi(\kappa_{i_0})$ is an equivalence.

(ii) $\Phi(D_2(S))\cong0$.

(iii) $\Phi$ satisfies elementary blow-up excision in arbitrary rank.

The above conditions further imply that $\Phi(\kappa_i)$ is an equivalence for every smooth closed pair $i$ when the Nisnevich-local criterion of Section 3 holds.
\end{corollary}
\begin{proof}
(i)$\Leftrightarrow$(ii) By lemma 5.10.

(ii)$\Leftrightarrow$(iii) By theorem 3.11.

The last conclusion is given by definition 3.2 and lemma 5.10.
\end{proof}
Take $\R=\R_2$ in what follows, and assume that

(1) the functor between theories preserves the projective parameter nullhomotopies and Thom twists (including $K$-theoretic additive identifications);

(2) the source side utilizes the Atiyah duality comparisons which are compatible with evaluation pairings.
\begin{definition}
Let $i:Z\hookrightarrow X$ be a smooth closed pair over $S$. Define
\[\gys_S^\defm(i):M_S(X)\xrightarrow{\widetilde\sigma_{1,i}}\fib(q_i)\xrightarrow{\kappa_i^{-1}}\Th_Z(N_i).\]
$\sigma_{1,i}$ is induced by the parameter point $1\in\PP^1$, $(X\times1)\cap(Z\times0)=\varnothing$, $X\to B_i=\Bl_{Z\times0}(X\times\PP^1)$ yields
\[\sigma_{1,i}:M_S(X)\longrightarrow M_S(B_i)\longrightarrow Q_i.\]
And the lift $\widetilde\sigma_{1,i}$ is given by the specified projective parameter nullhomotopy $u_1:\one_S\to\PP^1/0$ and $u_1\cong0$, $q_i\sigma_{1,i}\cong\id_{M_S(X)}\otimes u_1\cong0$.
\[\begin{tikzcd}
M_S(X)\arrow[d,"{\widetilde\sigma_{1,i}}"']\arrow[dr,"{\sigma_{1,i}}"]&&\\
\fib(q_i)\arrow[r]&Q_i\arrow[r,"q_i"]&L_X\cong M_S(X)\otimes(\PP^1/0)
\end{tikzcd}\]
And by the universal property of the fiber,
\[\widetilde\sigma_{1,i}:M_S(X)\to\fib(q_i).\]
$\kappa_i$ is invertible in $\R_2(S)$ according to corollary 5.11.
\end{definition}
\begin{proposition}
Suppose that $F:\R_2\to\E$ satisfies the specified compatibility above, then
\[F_S(\gys_S^\defm(i))\cong\gys_{\E,S}^\defm(i).\]
\end{proposition}
\begin{proof}
$F$ preserves the square from definition 5.9
\[\begin{tikzcd}
\Th_Z^{\R}(N_i)\arrow[r]\arrow[d]&Q_i^{\R}\arrow[d]\\0\arrow[r]&L_X^{\R}
\end{tikzcd}\longrightarrow
\begin{tikzcd}
\Th_Z^\E(N_i)\arrow[r]\arrow[d]&Q_i^\E\arrow[d]\\0\arrow[r]&L_X^\E
\end{tikzcd}\]
In the stable $\infty$-category $\fib(q_i)\cong\Sigma^{-1}\cofib(q_i)$, $F_S(\fib(q_i^{\R_2}))\cong\fib(F_S(q_i^{\R_2}))\cong\fib(q_i^\E)$, hence $F_S(\kappa_i^{\R_2})\cong\kappa_i^\E$ and $F_S((\kappa_i^{\R_2})^{-1})\cong(\kappa_i^\E)^{-1}$. Furthermore, $F$ preserves $h_i$: $q_i\sigma_{1,i}\cong0$, by the universal property of the fiber, $F_S(\widetilde\sigma_{1,i}^{\R_2})\cong\widetilde\sigma_{1,i}^\E$, then
\[F_S(\gys_S^\defm(i))\cong(\kappa_i^\E)^{-1}\circ\widetilde\sigma_{1,i}^\E\cong\gys_{\E,S}^\defm(i).\]
\end{proof}

\newcommand{\iHom}{\underline{\operatorname{Hom}}}
\begin{construction}
We construct the pair $e_p^{\alpha,\R}$ from $\alpha_p^\R:p_!\iso p_*$ and the pair $e_p^{\defm,\R}$ from $\gys^\defm$.

Let $p:Y\to B$ be a smooth projective morphism, define
\[M_p:=p_\#\one_Y\qquad T_p^!:=p_!\one_Y=p_\#\Sigma^{-\Omega_p}\one_Y\]
which gives $M_p=(T_p^!)^\vee$ in Atiyah duality. For arbitrary $K\in\R(B)$,
\(\Map_B(K\otimes M_p,\one_B)\cong\Map_B(p_\#(p^*K\otimes\one_Y),\one_B)\cong\Map_B(p_\#p^*K,\one_B),\)
by $p_\#\dashv p^*$ and the fact that $p^*$ is strong symmetric monoidal $p^*\one_B\cong\one_Y$, we obtain
\[\Map_B(K\otimes M_p,\one_B)\cong\Map_Y(p^*K,\one_Y).\]
Then by $p^*\dashv p_*$, we obtain
\[\Map_B(K\otimes M_p,\one_B)\cong\Map_Y(p^*K,\one_Y)\cong\Map_B(K,p_*\one_Y).\]
Consequently, by the Yoneda lemma,
\[p_*\one_Y\cong\iHom_B(M_p,\one_B),\]
and $\alpha_p(\one_Y):p_!\one_Y\iso p_*\one_Y$ corresponds to
\[\Map_B(T_p^!,\iHom_B(M_p,\one_B))\cong\Map_B(M_p\otimes T_p^!,\one_B),\]
that is,
\[e_p^\alpha:M_p\otimes T_p^!\longrightarrow\one_B.\]
For another pair, the second projection $\mathrm{pr}_2:Y\times_B Y\to Y$ gives
\[M_p\otimes T_p^!\cong\Th_{Y\times_B Y/B}(-\mathrm{pr}_2^*\Omega_p).\]
Let $\Delta:Y\to Y\times_B Y$, $y\mapsto(y,y)$ and
\[\Th_{Y/B}(-\Delta^*\mathrm{pr}_2^*\Omega_p+N_\Delta)\cong\Th_{Y/B}(-\id_Y^*\Omega_p+N_\Delta)\cong M_p\]
then
\[\Th_{Y\times_B Y/B}(-\mathrm{pr}_2^*\Omega_p)\xrightarrow{\gys^\defm(\Delta)}M_p.\]
The augmentation gives $p_\#\one_Y\cong p_\#p^*\one_B\xrightarrow{\delta}\one_B$, where $\delta:p_\#p^*\to\id$ is the counit. Thus $M_p\to\one_B$. We therefore obtain
\[e_p^\defm:M_p\otimes T_p^!\longrightarrow\one_B.\]
\end{construction}
\begin{lemma}
The pairs satisfy
\[[e_p^{\alpha,\R}]=[e_p^{\defm,\R}].\]
\end{lemma}
\begin{proof}
By the Atiyah duality [AHI24b, Construction 3.1], and by proposition 5.13, $F$ preserves
\[e_p^\defm:M_p\otimes T_p^!\xrightarrow{\gys^\defm(\Delta)}M_p\xrightarrow{\text{augmentation}}\one_B.\]
\end{proof}

\begin{lemma}
Suppose that $F$ preserves the following $G^\alpha_{f,i}$:

(1) For a Cartier pair $D\to W$ of smooth projective $B$-schemes, consider the structure morphism $M\to B$, where $M:=\Bl_{D\times0}(W\times\PP^1)$. Take the divisor at infinity $W_\infty\to M$ and the exceptional divisor $E\cong\PP_D(\mathcal O\oplus\nu_i)\to M$.

(2) For every rank 2 vector bundle $V/Z$ and structure morphism $\pi_V:\PP_Z(\mathcal O\oplus V)\to Z$, take the codimension 2 trivial line section
\[s_V:Z\to\PP_Z(\mathcal O\oplus V).\]
determined by $\mathcal O\to\mathcal O\oplus V$.

Then $F$ preserves all smooth projective traces.
\end{lemma}
\begin{proof}
By definition 5.5 $e(V):=s_V^*b_{\pi_V}$ and lemma 5.6 $b_{M/B}|_{W_\infty}=b_{W/B}$ $b_{M/B}|_E=b_{E/B}$, the lift $\lambda:D\times\PP^1\to M$ and the endpoint equivalence give
\[i^*b_{W/B}=s_{\nu_i}^*b_{E/B}.\]
$E\cong\PP_D(\mathcal O\oplus\nu_i)\to B$ can be decomposed as $E\xrightarrow{\pi_i}D\to B$. Proposition 5.2 $b_{qp}=b_p\cdot p^*b_q$ yields $b_{E/B}=b_{\pi_{\nu_i}}\pi_{\nu_i}^*b_{D/B}$ by $\pi_{\nu_i}\circ s_{\nu_i}=\id_D$. Consequently,
\[s_{\nu_i}^*b_{E/B}=i^*b_{W/B}=b_{D/B}\,e(\nu_i).\]
For $\mathrm{rk}\,V=2$, $s_V$ gives $e(V)=1$. For $\mathrm{rk}\,V=1$, consider $W=\PP_B^2$, $D=\PP_B^1\to\PP_B^2$, $j:W_\infty\to M$, by $e(\mathcal O^{\oplus2})=1$, $j^*b_{M/B}=b_{W/B}=b_{W/B}\,e(\mathcal O_W)$, since $s^*b_{W/B}=s^*b_{W/B}\,e(\mathcal O_B)$,
\[e(\mathcal O_B)=1.\]
Now let $L$ be an arbitrary line bundle over $Z$. The Cartier inclusion
$\PP_Z(\mathcal O\oplus L)\to\PP_Z(\mathcal O\oplus L\oplus\mathcal O)$ implies $e(L\oplus\mathcal O_Z)=1=e(\mathcal O_Z)$, therefore
\[e(L)=1,\quad e(\nu_i)=1\quad\text{and}\quad i^*b_{W/B}=b_{D/B}.\]
When $\mathrm{rk}\,\nu_i=2$, take an arbitrary smooth projective closed pair $i:Z\hookrightarrow W$, similarly construct the codimension 1 Cartier inclusions $W_\infty\to M$ and $E\to M$. The proof is analogous.

Lemma 5.6 and lemma 5.7 give $b_p=e(T_p)=1$, and proposition 5.2 then yields compatibility with all traces.
\end{proof}
We now handle the $[F_B(e_p^{\alpha,\R})]=[e_p^{\alpha,\E}]$.
\[\begin{tikzcd}
e^{\alpha,\R}\arrow[r,"?"]\arrow[d,equal,"5.15"']&e^{\alpha,\E}\arrow[d,equal]\\
e^{\defm,\R}\arrow[r,"F"]&e^{\defm,\E}
\end{tikzcd}\]
\begin{definition}[Normalization]
Denote all the structure morphisms $f$ and $g$ in the two families of triangles $D\xrightarrow i W\xrightarrow f B$ of lemma 5.16 as $\Pclass_{\mathrm{test}}$. We require
\[[e_p^{\alpha,\E}]=[e_p^{\defm,\E}]\]
in $\pi_0\Map_{\E(B)}(M_p\otimes T_p^!,\one_B)$ for every $p\in\Pclass_{\mathrm{test}}$.
\end{definition}
\begin{theorem}
Suppose that $F:\R_2\to\E$ satisfies (N), then $F$ preserves the two families of Gysin arrows in lemma 5.16. It furthermore preserves the traces of all smooth projective morphisms on arbitrary coefficients and $\beta_p:F_Bp_*^\R\iso p_*^\E F_Y$.
\end{theorem}
\begin{proof}
Fix a triangle $D\xrightarrow i W\xrightarrow f B$, $g=f\circ i$. By construction 5.14,
\(M_f=f_\#\one_W, M_g=g_\#\one_D, T_f^!=f_!\one_W, T_g^!=g_!\one_D, \text{gives}\)
\[\begin{tikzcd}M_g\arrow[r,"m_i"]\arrow[d,dash,"\text{dual}"']&M_f\arrow[d,dash,"\text{dual}"]\\T_g^!&T_f^!\arrow[l,"G^\alpha"']\end{tikzcd}\]
Since $\eta_i(\one_W):\one_W\to i_*\one_D$, $f_*\eta_i:f_*\one_W\to f_*i_*\one_D\to g_*\one_D$ corresponds to
\[\iHom_B(M_f,\one_B)\longrightarrow\iHom_B(M_g,\one_B),\]
for any $K\in\R(B)$, this amounts to pulling $f^*K\to\one_W$ back along $i:D\to W$ to obtain $g^*K\to\one_D$. This yields
\[\begin{tikzcd}[column sep=large]
&M_g\otimes T_f^!\arrow[dl,"{\id_{M_g}\otimes G^\alpha_{f,i}}"']\arrow[dr,"m_i\otimes\id_{T_f^!}"]&\\
M_g\otimes T_g^!\arrow[dr,"e_g^\alpha"']&\cong&M_f\otimes T_f^!\arrow[dl,"e_f^\alpha"]\\
&\one_B&
\end{tikzcd}\]
By $T_g^!\xrightarrow[\alpha_g(\one_D)]{\sim}g_*\one_D\iso\iHom_B(M_g,\one_B)$, there exists
$\Map_B(T_f^!,T_g^!)\cong\Map_B(T_f^!,\iHom_B(M_g,\one_B))\cong\Map_B(M_g\otimes T_f^!,\one_B)$,
$u\mapsto e_g^\alpha\circ(\id_{M_g}\otimes u)$
for arbitrary $u:T_f^!\to T_g^!$. Consequently, $[e_g^\alpha\circ(\id\otimes u)]=[e_g^\alpha\circ(\id\otimes v)]$ gives
\[[u]=[v]\]
for $u,v:T_f^!\to T_g^!$, that is, $G^\alpha$ can be uniquely determined.

The compatibility follows from $F_B(m_i^\R)\cong m_i^\E$, $[F_B(e_f^{\alpha,\R})]=[F_B(e_f^{\defm,\R})]$, $[F_B(e_g^{\alpha,\R})]=[F_B(e_g^{\defm,\R})]$. Proposition 5.13 and (N) give $[F_B(e^{\alpha,\R})]=[e^{\alpha,\E}]$ for $f,g$.

Applying $F_B$ to the equation above yields
\[[F_B(G_{f,i}^{\alpha,\R})]=[G_{f,i}^{\alpha,\E}].\]
Lemma 5.4 and lemma 5.16 give $b_p(F)=1$ and $\beta_p:F_Bp_*^\R\iso p_*^\E F_Y$ for $p$.
\end{proof}
\begin{corollary}[Conditional initiality]
Let $\E$ satisfy (N). If for every such $\E$ the mapping space satisfies $\Map_{\mathrm{PB}}(\R_2,\E)\cong *$, then $\R_2$ is initial.
\end{corollary}
\begin{proof}
By theorem 5.18, the morphisms $F\in\Map_{\mathrm{PB},\tr}(\R_2,\E)\subseteq\Map_{\mathrm{PB}}(\R_2,\E)$ that preserve all smooth projective traces form a union of connected components of the mapping space. Hence
\[\Map_{\mathrm{PB},\tr}(\R_2,\E)\cong\Map_{\mathrm{PB}}(\R_2,\E)\cong *.\]
\end{proof}

\section{Low-rank generation conjecture}
The common blow-up of $Z\subset W\subset X$ in Section 3 and the deformation Gysin construction of Section 5 suggest a low-rank generation principle inspired by diagrams. Take the $\ell_S:\C_0(S)\longrightarrow\R_2(S)$ denote $\mathcal L_{D_2}[P^{-1}]$ of $\C_0$, and for a smooth closed pair $i:Z\hookrightarrow X$, write $\D$ for the following class of motivic diagrams with boundaries:

(1) $\kappa_i:\Th_Z(N_i)\longrightarrow\fib(q_i)$.

(2) $\gys_S^\defm(i):M_S(X)\xrightarrow{\widetilde\sigma_{1,i}}\fib(q_i)\xrightarrow{\kappa_i^{-1}}\Th_Z(N_i)$ and the pairing $e_p^\defm$.

(3) Gysin compatibility with respect to base change, external products and compositions.
\begin{definition}[Bounded-rank presentation]
For the rank of the conormal bundle of a closed immersion, fix an integer $r\geq2$ and define the presentation of rank at most $r$ as a marked diagram $D\in\D$ obtained by a well-founded construction as follows:

(1) Arbitrary ranks of schemes, closed immersions, blow-ups, strict transforms, exceptional divisors and codimension at most $r$ blow-up excision of blow-up squares are allowed. The basic comparisons of $D$ are restricted to at most $r$; Furthermore, for arbitrary ranks, nullhomotopies of the projective parameter, Thom twists, and their $K$-theoretic additivity identifications together with their functoriality are allowed.

(2) The basic operations in stable $\infty$-categories are allowed when $D$ is sent by $M(\cdot)$. The Nisnevich descent is allowed.

(3) The presentation can recover the diagram $D$ relative to its $\R_2$-valued boundary.
\end{definition}
\begin{conjecture}
There exists a finite integer $r\geq2$ such that the following conditions hold:

(1) Every smooth blow-up excision diagram admits a presentation whose inputs are blow-up excision relations of rank at most two. This presentation gives a rank 2 generation of higher rank defects in $\C_0(S)$.

(2) For every diagram $D\in\D$, there exists a bounded-rank presentation of definition 6.1 in which every blow-up excision is given by a presentation as in (1). After $\ell_S$, the presentation recovers $D$.
\end{conjecture}
\begin{remark}
Let $Z\xrightarrow i Y\xrightarrow j X$ be two composable closed immersions between smooth $S$-schemes. The conormal exact sequence $0\to i^*N_j\to N_{j\circ i}\to N_i\to0$
induces a Thom identification
\[\Th_{Z/S}(N_i+i^*N_j)\cong\Th_{Z/S}(N_{j\circ i}).\]
By definition 5.12, it determines a triangle
\[\begin{tikzcd}
M_S(X)\arrow[rr,"\gys^\defm(j)"]\arrow[dr,"\gys^\defm(j\circ i)"']&&\Th_{Y/S}(N_j)\arrow[dl,"\gys^\defm(i)"]\\
&\Th_{Z/S}(N_{j\circ i})&
\end{tikzcd}\]
Conjecture 6.2 further requires the homotopy $H_{i,j}$ to admit a bounded rank presentation.
\end{remark}
\begin{remark}
Whether the generation principle can be extended to higher coherence with the same rank bound is a more general question.
\end{remark}


\renewcommand{\refname}{References}


\begin{thebibliography}{AHI24a}
\bibitem[Ayo07a]{Ayo07a} Joseph Ayoub. Les six op\'erations de Grothendieck et le formalisme des cycles \'evanescents dans le monde motivique. I. Ast\'erisque, (314): x+466 pp. (2008), 2007.
\bibitem[Ayo07b]{Ayo07b} Joseph Ayoub. Les six op\'erations de Grothendieck et le formalisme des cycles \'evanescents dans le monde motivique. II. Ast\'erisque, (315): vi+364 pp. (2008), 2007.
\bibitem[AHI24a]{AHI24a} T. Annala, M. Hoyois, and R. Iwasa. Algebraic cobordism and a Conner-Floyd isomorphism for algebraic K-Theory. arXiv: 2303.02051.
\bibitem[AHI24b]{AHI24b}
T. Annala, M. Hoyois, and R. Iwasa.
Atiyah duality for motivic spectra.
arXiv:2403.01561, 2024.
\bibitem[AI25]{AI25} T. Annala and R. Iwasa. Motivic spectra and universality of K-Theory. arXiv 2204.03434.
\bibitem[CD19]{CD19} Denis-Charles Cisinski and Fr\'ed\'eric D\'eglise. Triangulated categories of mixed motives. Springer Monographs in Mathematics. Springer, Cham, 2019.
\bibitem[DG22]{DG22} B. Drew and M. Gallauer. The universal six-functor formalism. Annals of K-Theory 7 (2022), 599--649.
\bibitem[Ful98]{Ful98} W. Fulton. Intersection Theory. 2nd ed., Springer, 1998.
\bibitem[Lur17]{Lur17} Jacob Lurie. Higher Algebra. 2017.
\bibitem[MV99]{MV99} Fabien Morel and Vladimir Voevodsky. $\A^1$-homotopy theory of schemes. Inst. Hautes \'Etudes Sci. Publ. Math., (90):45--143 (2001), 1999.
\bibitem[Tan26]{Tan26} L. Tang. The $\PP^1$-motivic Gysin map, arXiv:2604.24888, 2026.
\end{thebibliography}
\end{document}